\documentclass[11pt]{article}
\usepackage[T1]{fontenc}
\usepackage[utf8]{inputenc}
\usepackage{lmodern,amsmath,amssymb,amsthm,mathtools,booktabs}
\usepackage[a4paper,margin=26mm,top=24mm,bottom=25mm]{geometry}
\usepackage{microtype}
\usepackage{xcolor}
\usepackage{fontawesome5}

\definecolor{linkblue}{RGB}{23,70,115}
\usepackage[colorlinks=true,allcolors=linkblue,bookmarksnumbered]{hyperref}

\newtheorem{theorem}{Theorem}[section]
\newtheorem{lemma}[theorem]{Lemma}
\newtheorem{corollary}[theorem]{Corollary}
\newtheorem{proposition}[theorem]{Proposition}
\theoremstyle{remark}

\newcommand{\R}{\mathbb R}
\newcommand{\Sph}{\mathbb S}
\newcommand{\E}{\mathbb E}
\newcommand{\cM}{\mathcal M_k}
\newcommand{\cE}{\mathcal E_n}
\newcommand{\ip}[2]{\langle #1,#2\rangle}
\newcommand{\norm}[1]{\lVert #1\rVert}
\DeclareMathOperator{\tr}{tr}
\DeclareMathOperator{\rank}{rank}
\DeclareMathOperator{\Diag}{Diag}
\DeclareMathOperator{\grad}{grad}
\DeclareMathOperator{\Hess}{Hess}
\DeclareMathOperator{\SDP}{SDP}
\DeclareMathOperator{\OPT}{OPT}
\DeclareMathOperator{\Sym}{Sym}
\DeclareMathOperator{\Range}{range}
\DeclareMathOperator{\spn}{span}
\newcommand{\one}{e}
\newcommand{\astar}{a_\ast}
\newcommand{\tfracd}{\tfrac{\tau}{2}}
\AtBeginDocument{%
  \setlength{\abovedisplayskip}{8pt plus 2pt minus 3pt}%
  \setlength{\belowdisplayskip}{8pt plus 2pt minus 3pt}%
}

\title{Sharp Curvature Guarantees and a Cost-Rank Threshold\\
for Positive Semidefinite Optimization over Products of Spheres}

\author{Hanhan Wang \quad Yong Xia\\[0.5em]
  {\normalsize School of Mathematical Sciences, Beihang University, Beijing, China}
  }
\date{}
\makeatletter

\renewcommand{\maketitle}{%
  \begin{center}
    {\fontsize{14}{17}\selectfont\bfseries\@title\par}
    \vspace{0.8em}
    {\fontsize{12}{15}\selectfont \@author\par}
  \end{center}
    \vspace{0.6em}
}  
\makeatother
\begin{document}
\maketitle
\noindent\faGithub\ \textbf{Lean~4 formalization:}
\url{https://github.com/NPU-HanhanWang/sharp_psd_landscape/}
\vspace{1.5em}
\begin{abstract}
We study the maximization of $F_Q(Y)=\ip{Q}{YY^\top}$ over matrices
$Y\in\R^{n\times k}$ with unit-norm rows, where $Q\succeq0$ and $k\ge2$.
A centered-projector identity yields a matrix certificate implying
$F_Q(Y)\ge(1-1/k)\SDP(Q)-n\tau/2$ whenever the largest Riemannian
Hessian eigenvalue is at most $\tau\ge0$, without a first-order condition.
Both coefficients are sharp, but for nonzero PSD costs equality at
$\tau=0$ is impossible at a local maximum. A diagonal shift extends
the bound to arbitrary symmetric costs, improving the SDP-range
loss coefficient from $1/(k-1)$ to $1/k$ in the standard
Grothendieck-type bound. If $\rank(Q)\le k$, every second-order critical
point solves the SDP; cost rank $k+1$ already permits strict nonglobal
local maxima modulo orthogonal symmetry approaching the sharp ratio.
A weighted moment construction and a Hessian decomposition yield
sharp finite examples with only $k(k+1)$ rows. At cost rank $k+1$ we
characterize all second-order critical points attaining the bound at
$\tau=0$, up to row signs and inactive indices, and relate them to the
earlier critical projector example of Rakoto Endor and Waldspurger.
Finally, for the framework of local optimization followed by the best
hyperplane cut, the sharp worst-case ratio at width $k$ is
$(k-1)(\Gamma(k/2)/(\sqrt\pi\,\Gamma((k+1)/2)))^2$, recovering
$4/\pi^2$ at width two.
\end{abstract}

\section{Introduction}
Consider positive semidefinite binary quadratic maximization
\begin{equation}\label{eq:bqp}
 \OPT(Q)=\max_{x\in\{-1,1\}^n}x^\top Qx,\qquad Q\succeq0,
\end{equation}
and its elliptope relaxation
\begin{equation}\label{eq:sdp}
 \SDP(Q)=\max\{\ip{Q}{X}:X\succeq0,\ X_{ii}=1\ (i\in[n])\}.
\end{equation}
The semidefinite approach to quadratic approximation was developed in
particular by Goemans and Williamson~\cite{GW95} and
Nesterov~\cite{Nes98}; see also the handbook chapter~\cite{NWY00}.
For~\eqref{eq:bqp}, Gaussian hyperplane rounding provides the classical
$2/\pi$ guarantee relative to~\eqref{eq:sdp}. Finite-dimensional refinements
and rank-constrained Grothendieck inequalities are studied
in~\cite{BOFV10,BOFV14}. These results distinguish the rank of a vector
configuration, the rank of the cost, and the rank of an SDP optimizer.
These three notions will remain distinct throughout this paper.

A computationally attractive alternative is to optimize the factorized
problem
\begin{equation}\label{eq:factor}
 \max_{Y\in\mathcal M_k}F_Q(Y),\qquad
 \mathcal M_k=\{Y\in\R^{n\times k}:\norm{y_i}=1\},\qquad
 F_Q(Y)=\ip{Q}{YY^\top}.
\end{equation}
Here $y_i\in\R^k$ denotes the transpose of row $i$ of $Y$.
Burer, Monteiro, and Zhang~\cite{BMZ02} introduced the rank-two angular
relaxation and specialized hyperplane rounding for Max-Cut and other
binary quadratic programs. Their method is explicitly a heuristic: the
value of a locally optimized rank-two point is not automatically an upper
bound on the binary optimum. General low-rank semidefinite formulations
and their optimality certificates appear in~\cite{BM03,BM05,JBAS10}.

There are three complementary landscape questions. The first asks whether
every second-order critical point is globally optimal. Generic results
based on the number of constraints were obtained
in~\cite{BVB16,BVB20}. Waldspurger and Waters~\cite{WW20} established
limitations even when the SDP optimizer has rank one; further worst-case
failures above the Barvinok--Pataki bound appear in~\cite{OSV22}.
For structured synchronization problems, deterministic and statistical
benign-landscape results include~\cite{BBV16,Boumal16,REW25,McRae26}.
In particular, Rakoto Endor and Waldspurger~\cite{REW25} obtain a sharp
condition involving the condition number of the Laplacian associated
with a rank-one SDP solution. McRae~\cite{McRae26} allows diagonal
preconditioning in this type of condition. These assumptions concern a
dual certificate at a rank-one solution. Our cost-rank condition applies
without assuming a rank-one SDP solution.

The second question asks how poor a second-order point can be when
global optimality fails. Montanari~\cite{Mon16} initiated a general
Grothendieck-type analysis of local maxima. Mei, Misiakiewicz, Montanari,
and Oliveira~\cite{MMMO17} prove, for arbitrary symmetric $A$, a bound of
the form
\begin{equation}\label{eq:mmmo}
 F_A(Y)\ge\SDP(A)-\frac{\SDP(A)+\SDP(-A)}{k-1}
                     -\frac{n\tau}{2}
\end{equation}
at an approximate concave point. For $Q\succeq0$, a standard consequence
has multiplicative coefficient $1-1/(k-1)$, which gives no positive
coefficient at width two. The use of second-order conditions together
with Schur products is already present in Bandeira, Boumal, and
Voroninski~\cite[Lemma 8]{BBV16}, including an approximate-curvature
version, in their analysis of planted synchronization models.
We use this established line of reasoning and retain a positive term
that can be bounded more sharply for positive semidefinite costs.

The third question concerns the structure of extremal points: whether
true local maxima can attain the sharp bound, and whether equality
at the first cost rank admitting nonglobal second-order critical points
forces a particular form of the cost and factor.

\paragraph{Results and scope.}
Our results address these questions through three related contributions.
\begin{enumerate}\setlength{\itemsep}{2pt}\setlength{\parskip}{0pt}
\item \emph{Sharp curvature guarantees.} A matrix certificate yields
\[
 F_Q(Y)\ge\frac{k-1}{k}\SDP(Q)-\frac{n\tau}{2}
\]
without stationarity. For nonzero PSD costs the bound at $\tau=0$
is strict at every local maximum. An optimal diagonal shift extends
the result to arbitrary symmetric costs and replaces $k-1$ by $k$
in the denominator of the SDP-range term in~\eqref{eq:mmmo}.
\item \emph{Exact cost-rank threshold.} If $\rank(Q)\le k$, every
second-order critical point solves the SDP. At rank $k+1$ we also
bound the SDP suboptimality by $\OPT(Q)/k$. For $k\ge3$, nonpositive
Hessian curvature alone implies stationarity.
\item \emph{Extremal structure.} A weighted moment construction gives
strict nonglobal local maxima modulo orthogonal symmetry at cost rank
$k+1$, with ratios approaching $(k-1)/k$. A simplex-edge frame with
$k(k+1)$ rows suffices. At the critical parameter the constructed point
is a degenerate saddle. Conversely, at cost rank $k+1$, every
second-order critical point attaining the bound at $\tau=0$ has the
weighted moment structure, up to row signs and inactive indices.
\end{enumerate}
In the sharpness examples the SDP has a unique rank-one optimizer and
the binary and SDP optima coincide. Thus the gap measures a
factorization-landscape loss rather than an SDP integrality gap.
As an application, we establish sharp ratios for local optimization
followed by the best hyperplane cut at arbitrary width, including
$4/\pi^2$ at width two.

\paragraph{Attribution of the extremal construction.}
The critical projector construction is not new. In the notation of this
paper, Appendix A.1 of Rakoto Endor and Waldspurger~\cite{REW25}
uses, for a centered tight frame,
\[
 C=(k-1)P_Y+kP_e-kI,
\]
where $P_Y$ and $P_e$ are the orthogonal projectors onto $\operatorname{range}(Y)$
and $\R e$. Adding $kI$ and dividing by $k-1$ gives precisely the
critical cost used below. A diagonal change adds a constant to the
objective on $\mathcal M_k$ and leaves its landscape unchanged, but it
does change multiplicative objective ratios. We explicitly retain that
normalization. Our analysis gives the PSD objective-ratio interpretation,
a sharp curvature guarantee, an exact cost-rank boundary, a weighted
equality classification, and strict local-maximizer perturbations under
weaker moment assumptions. Complete Hessian spectra are given for two
explicit finite frames. We do not claim the critical projector
example itself as an independent construction.

\paragraph{Algorithmic context.}
The present results concern landscape quality and certificates. They do
not introduce a new low-rank SDP solver. Riemannian trust-region methods
with complexity guarantees are available in~\cite{MMMO17,BAC19};
Erdogdu, Ozdaglar, Parrilo, and Vanli~\cite{EOPV22} give the BCM2
coordinate-maximization method with a Lanczos curvature oracle.
Our inequalities can be combined with such approximate-curvature
algorithms. The binary ratios below do not improve the classical
$2/\pi$ algorithm for unrestricted PSD costs.

\section{Curvature conditions and the sharp PSD bound}\label{sec:bound}
Throughout, $k\ge2$, $e$ is the all-ones vector and $\cE$ is the
feasible set in~\eqref{eq:sdp}. We use the Frobenius metric
$\ip{B}{C}=\tr(B^\top C)$ on $\cM$. Define
\[
 d_i=y_i^\top(QY)_i,\quad D=\Diag(d),\quad
 P_i=I-y_i y_i^\top,\quad
 T_Y\cM=\{V:y_i^\top v_i=0\text{ for all }i\}.
\]
Rows such as $(QY)_i$ and $v_i$ are written as column vectors.
Projecting the Euclidean gradient and differentiating along row-wise
great circles with initial velocity $V$ gives
\begin{equation}\label{eq:derivatives}
 \grad F_Q(Y)=2(Q-D)Y,\qquad
 \ip{V}{\Hess F_Q(Y)[V]}=2\ip{V}{(Q-D)V}.
\end{equation}
Indeed, row $i$ has acceleration $-\norm{v_i}^2y_i$ at time zero.
Also $\tr D=F_Q(Y)$. We call $Y$ \emph{$\tau$-concave} if
$\Hess F_Q(Y)\preceq\tau I$ on $T_Y\cM$, with $\tau\ge0$.
A second-order critical point is stationary and $0$-concave.

\begin{theorem}[Sharp approximate-curvature guarantee]\label{thm:bound}
Let $Q\succeq0$ and $c=(k-1)/k$. Every $\tau$-concave point
$Y\in\cM$ satisfies
\begin{equation}\label{eq:main-bound}
 F_Q(Y)\ge \frac{k-1}{k}\,\SDP(Q)-\frac{n\tau}{2}.
\end{equation}
No first-order condition is needed. Both the multiplicative coefficient
and, with that coefficient fixed, the additive-error coefficient are sharp.
\end{theorem}

\begin{proof}
The centered projectors $P_i-cI$ are traceless and have squared
Frobenius norm $c$. Their normalized Gram matrix $G$ satisfies
\[
 G_{ij}=\frac{\ip{P_i-cI}{P_j-cI}}{c},\qquad
 \frac{\tr(P_iP_j)}{k-1}=c+\frac{G_{ij}}k .
\]
Fix $x\in\R^n$. Test~\eqref{eq:derivatives} on the $k$ tangent fields
$v_i^{(p)}=x_iP_i e_p$, where $e_p$ is a coordinate vector.
Summing over $p$ and dividing by $k-1$ gives
\[
 \sum_{i,j} Q_{ij}x_ix_j\frac{\tr(P_iP_j)}{k-1}
 \le\sum_i(d_i+\tfracd)x_i^2 .
\]
Since $x$ is arbitrary and $Q\circ G\succeq0$ by the Schur product
theorem, we obtain the matrix certificate
\begin{equation}\label{eq:certificate}
 D+\tfracd I\succeq cQ+\frac1k(Q\circ G)\succeq cQ ,
\end{equation}
where $\circ$ denotes entrywise multiplication. Pairing with any
$X\in\cE$ gives $F_Q(Y)+n\tau/2\ge c\ip{Q}{X}$.
Maximize over $X$. Sharpness follows from Theorem~\ref{thm:sharp}.
\end{proof}

\begin{corollary}[Computable upper certificate]\label{cor:cert}
If $\bar\tau\ge0$ is a certified upper bound on the top Hessian eigenvalue,
then
\[
 \OPT(Q)\le\SDP(Q)\le \frac{k}{k-1}
 \left(F_Q(Y)+\frac{n\bar\tau}{2}\right).
\]
\end{corollary}
An eigenvalue estimate with a proved absolute error $\eta$ can be
increased by $\eta$ and truncated below at zero. A Rayleigh quotient
alone need not upper-bound the top eigenvalue.

\paragraph{Equality and local maxima.}\label{sec:strict}
If $Y$ is second-order critical and $F_Q(Y)=c\SDP(Q)$, then for
\emph{every} SDP optimizer $X=UU^\top$,
\begin{equation}\label{eq:equality}
 QY=DY,\qquad cQU=DU.
\end{equation}
The first identity is stationarity. For the second,
$D-cQ\succeq0$ by~\eqref{eq:certificate} and
$\ip{D-cQ}{UU^\top}=0$.

\begin{theorem}[Nonattainment at local maxima]\label{thm:strict}
If $Q\succeq0$ and $Q\ne0$, every local maximizer satisfies
$F_Q(Y)>c\SDP(Q)$.
\end{theorem}

\begin{proof}
Suppose a local maximizer attains $F=F_Q(Y)=c\SDP(Q)$.
We have $\SDP(Q)\ge\tr Q>0$. Fix an optimal $UU^\top$ with
$U\in\R^{n\times m}$. Let $B=UW$, where $W\in\R^{m\times k}$ has independent entries
taking the values $0,\sqrt3,-\sqrt3$ with probabilities
$2/3,1/6,1/6$, respectively. Put
\[
 L_t=Y+ctB,\qquad z_i(t)=\frac{y_i+t b_i}{\norm{y_i+t b_i}},
 \qquad Z_t=(z_i(t)^\top)_{i=1}^n.
\]
The two different step lengths ensure that $QL_t=D(Y+tB)$.
Consequently,
\begin{align}
 \E\ip{Z_t}{QL_t}&=\sum_i d_i\,\E\norm{y_i+t b_i},
       \label{eq:cross}\\
 \E F_Q(L_t)&=F+c^2t^2 k \SDP(Q)=F(1+(k-1)t^2),\label{eq:norm}
\end{align}
where we used $\E BB^\top=kUU^\top$.

The first four moments of each entry of $W$ are $0,1,0,3$.
By independence and $\norm{u_i}=1$, each $b_i$ therefore matches a
standard Gaussian vector through degree four. For $s=y_i^\top b_i$
and $r=\norm{P_i b_i}^2$, expand $\sqrt{(1+ts)^2+t^2r}$.
Since $W\overset{d}{=}-W$, each $b_i$ has a symmetric distribution.
For sufficiently small $|t|$, the norm is analytic in $t$ for every
realization, and the finite support of $W$ permits a common neighborhood
of analyticity. Its expectation is therefore even and analytic, so the
remainder after the fourth-order term is $O(t^6)$. Since $\E r=\E s^2r=k-1$ and
$\E r^2=(k-1)(k+1)$, we get
\begin{align*}
 \E\norm{y_i+t b_i}
 &=1+\tfrac12 t^2\E r
    +\tfrac18 t^4\E(4s^2r-r^2)+O(t^6)\\
 &=1+\tfrac{k-1}{2}t^2-\tfrac{(k-1)(k-3)}{8}t^4+O(t^6).
\end{align*}
The remainder can be taken uniformly over the finitely many rows.
Cauchy--Schwarz applied to $Q^{1/2}Z_t$ and $Q^{1/2}L_t$ in
$L^2$, together with~\eqref{eq:cross}--\eqref{eq:norm}, now gives
\[
 \E F_Q(Z_t)\ \ge\
 \frac{(\E\ip{Z_t}{QL_t})^2}{\E F_Q(L_t)}
 =F\left(1+\frac{k-1}{2}t^4+O(t^6)\right)>F
\]
for small nonzero $t$. Yet all possible $Z_t$ lie in the neighborhood
of local maximality for sufficiently small $t$, a contradiction.
\end{proof}

\begin{corollary}[Real symmetric costs]\label{cor:symmetric}
Let $A$ be any real symmetric matrix. If $\Hess F_A(Y)\preceq\tau I$
with $\tau\ge0$, then
\begin{equation}\label{eq:range}
 F_A(Y)\ge\SDP(A)-\frac{\SDP(A)+\SDP(-A)}{k}
                  -\frac{n\tau}{2}.
\end{equation}
At a local maximum the inequality with $\tau=0$ is strict whenever
$\SDP(A)+\SDP(-A)>0$.
\end{corollary}
\begin{proof}
By SDP duality, choose $b$ attaining
\[
 \max\{e^\top b:A-\Diag(b)\succeq0\}
   =\min_{X\in\cE}\ip{A}{X}=-\SDP(-A).
\]
The minimum problem is strictly feasible at $I$.
Set $Q=A-\Diag(b)\succeq0$. Then
\[
 F_Q(Y)=F_A(Y)+\SDP(-A),\qquad
 \SDP(Q)=\SDP(A)+\SDP(-A).
\]
The shift preserves the Hessian and local maximizers. Substitution
in Theorem~\ref{thm:bound} gives~\eqref{eq:range}. If the SDP range
is positive, $Q\ne0$, so Theorem~\ref{thm:strict} gives strictness.
\end{proof}

Thus the denominator in~\eqref{eq:mmmo} improves from $k-1$ to $k$.
Computing the optimal shift can itself require an SDP. A simple
choice for any PSD cost $Q$ is to subtract $\lambda_{\min}(Q)I$.
This improves~\eqref{eq:main-bound} by $n\lambda_{\min}(Q)/k$.
A diagonal shift may change the rank, so the next section concerns
the stated PSD cost.

\section{The cost-rank threshold}\label{sec:rank}
When $Y$ is stationary, $D-Q\succeq0$ certifies $F_Q(Y)=\SDP(Q)$ by
weak duality. The next argument counts how many eigenvalues can
obstruct this certificate.

\begin{theorem}\label{thm:rank}
Let $Q\succeq0$ and $\rank Q\le k$. Every second-order critical
point solves the SDP. In particular, a stationary point with value
below $\SDP(Q)$ has a direction of strictly positive curvature.
\end{theorem}

\begin{proof}
Delete zero rows and columns of $Q$, which have no effect on either
optimum. The claim is immediate if none remain. On the remaining
indices, $Q_{ii}>0$ by positive semidefiniteness. Testing a tangent
field supported on row $i$ gives $d_i\ge Q_{ii}$, so $D\succ0$.

If $Yz=0$ for some unit $z$, every $xz^\top$ is tangent and
\eqref{eq:derivatives} gives $x^\top(D-Q)x\ge0$ for all $x$.
Otherwise, stationarity implies
\begin{equation}\label{eq:B}
 B=D^{-1/2}QD^{-1/2},\qquad B(D^{1/2}Y)=D^{1/2}Y .
\end{equation}
The $k$ independent columns already account for all possible nonzero
eigenvalues of $B$. Thus $B\preceq I$, again giving $D-Q\succeq0$.
\end{proof}

\begin{corollary}[The first rank above the threshold]\label{cor:binary}
If $Q\succeq0$ has rank $k+1$, every second-order critical point satisfies
\[
 \SDP(Q)-F_Q(Y)\le \frac{\OPT(Q)}{k}.
\]
\end{corollary}
\begin{proof}
Suppose $F_Q(Y)<\SDP(Q)$. As above, $Y$ has full column rank on the
retained indices. Now $B=P+\lambda uu^\top$, where $P$ projects onto
$\Range(D^{1/2}Y)$, $\norm u=1$ and $Pu=0$. We have $\lambda>1$
by nonoptimality and $\lambda\le1/c$ by~\eqref{eq:certificate}.
With $v=D^{1/2}u$, this gives $Q-D\preceq(\lambda-1)vv^\top$
and $Q\succeq\lambda vv^\top$. Hence for an optimal $X$,
\[
 \SDP(Q)-F_Q(Y)\le(\lambda-1)v^\top Xv
 \le\frac{\lambda}{k}\norm v_1^2\le\frac{\OPT(Q)}{k}.
\]
Here $|X_{ij}|\le1$, and choosing signs to agree with $v$ gives the
last inequality. The examples in Section~\ref{sec:sharp} attain equality.
\end{proof}

\begin{proposition}[When curvature forces stationarity]\label{prop:auto}
For $k\ge3$ and $Q\succeq0$, every $0$-concave point is
stationary. In particular, Theorem~\ref{thm:rank} then requires only
the Hessian test.
\end{proposition}
\begin{proof}
Put $H=Q-D$ and $R=HY$. For $\Omega_{pq}=e_pe_q^\top-e_qe_p^\top$
the fields $Y\Omega_{pq}$ are tangent. Each term in
\[
 \sum_{p<q}\ip{Y\Omega_{pq}}{HY\Omega_{pq}}
  =(k-1)\ip{Y}{HY}=0
\]
is nonpositive. Thus each field lies in the kernel of the tangent
Hessian. By linearity, $R\Omega$ is normal for every skew-symmetric
$\Omega$. If $r_i\ne0$, then $r_i\perp y_i$. Pick a nonzero
$w\perp\{r_i,y_i\}$ and set $\Omega=r_iw^\top-wr_i^\top$.
Row $i$ of $R\Omega$ is $\norm{r_i}^2w^\top$, contradicting normality.
\end{proof}
The proof also applies to symmetric costs. At width two take $n=2$, $Q=\one\one^\top$ and $Y=I_2$.
Tangent matrices have zero diagonal, so the Hessian vanishes, yet
$\grad F_Q(Y)\ne0$ and $F_Q(Y)=2<4=\SDP(Q)$.

\section{A finite moment construction and its Hessian}\label{sec:sharp}
Unit weights suffice for sharpness. Positive weights allow a classification
of all second-order critical points attaining~\eqref{eq:main-bound} at rank $k+1$.

\subsection{A decomposition with two terms}
Let $d_i>0$, $D=\Diag(d)$, $T=\sum_i d_i$ and
$\E_d f(y)=T^{-1}\sum_i d_i f(y_i)$. Assume
\begin{equation}\label{eq:moments}
 \E_d y=0,\qquad \E_d yy^\top=I/k,\qquad \E_d y^{\otimes3}=0.
\end{equation}
The last condition means that all cubic monomials average to zero.
For $a>1$ define
\begin{equation}\label{eq:Qa}
 Q_a=\frac{a\,dd^\top+kDYY^\top D}{T},\qquad
 P_e=\frac{\one d^\top}{T},\qquad P_Y=\frac{kYY^\top D}{T}.
\end{equation}
In the inner product $\ip{V}{W}_D=\tr(V^\top DW)$, the last two
matrices are orthogonal projections onto the mutually orthogonal
spaces $\R\one$ and $\Range Y$, acting on each column.
Thus $Q_a=D(aP_e+P_Y)$ is PSD of rank $k+1$, $Q_aY=DY$, and
\begin{equation}\label{eq:values}
 F_{Q_a}(Y)=T,\qquad \OPT(Q_a)=\SDP(Q_a)=aT.
\end{equation}
Indeed, $aD-Q_a\succeq0$ has kernel $\R\one$. The feasible matrix
$\one\one^\top$ attains the upper bound $aT$, and any optimizer must
have range in this kernel. Hence the optimizer is unique.

\begin{lemma}[Two orthogonal components]\label{lem:decomp}
Let $C(b)$ have rows $(P_i b)^\top$. Every tangent field can be written
uniquely as $V=C(b)+W$ with $d^\top W=0$, and
\begin{equation}\label{eq:decomp}
 \tfrac12\ip{V}{\Hess F_{Q_a}(Y)[V]}
   =(ac-1)\norm{C(b)}_D^2-\norm{(I-P_Y)W}_D^2 .
\end{equation}
The Hessian on the left always uses the Frobenius metric.
\end{lemma}
\begin{proof}
The weighted mean of $C(b)$ is $cb$, so take $b=V^\top d/(cT)$.
Tangency gives $\ip{C(b)}{W}_D=b^\top W^\top d=0$.
The first and third moments give $P_Y C(b)=0$.
Finally, $\norm{P_e C(b)}_D^2=Tc^2\norm b^2=c\norm{C(b)}_D^2$.
Insert these identities into
$a\norm{P_e V}_D^2+\norm{P_Y V}_D^2-\norm V_D^2$,
which equals the left side by~\eqref{eq:derivatives}.
\end{proof}

\paragraph{Relation to the earlier critical example.}\label{rem:overlap}
With $d_i=1$ and $\astar=1/c$, the cost in
\cite[Appendix~A.1]{REW25} is exactly
\[
 (k-1)Q_{\astar}-kI=(k-1)P_Y+kP_e-kI .
\]
Their proof also separates the fields $C(b)$ at this parameter.
The positive scaling and diagonal shift preserve local maximizers
and second-order critical points. The shift changes objective ratios,
so we use the PSD representative~\eqref{eq:Qa} throughout.

\subsection{Strict local maxima on a small frame}
We say that a local maximum is \emph{strict modulo rotations} if all
nearby feasible points outside $\{YO:O\in O(k)\}$ have smaller value.

\begin{theorem}[Sharpness]\label{thm:sharp}
Take $d_i=1$ and assume~\eqref{eq:moments} and
\begin{equation}\label{eq:span}
 \spn\{y_i y_i^\top:1\le i\le n\}=\Sym_k,
\end{equation}
where $\Sym_k$ is the space of real symmetric $k\times k$ matrices.
These conditions hold with $n=k(k+1)$. For these frames the family~\eqref{eq:Qa} has the following properties.
\begin{enumerate}\setlength{\itemsep}{2pt}\setlength{\parskip}{0pt}
 \item If $1<a<\astar$, then $Y$ is a nonglobal local maximum,
 strict modulo rotations, with $F_{Q_a}(Y)/\SDP(Q_a)=1/a$.
 \item If $a=\astar$, then $Y$ is a second-order critical point
 attaining $F_{Q_a}(Y)=c\SDP(Q_a)$. It is a degenerate saddle:
 its Hessian has no positive eigenvalue, but arbitrarily close feasible
 points have larger value, and there are directions of strictly negative
 curvature.
 \item For every $\tau\ge0$, setting $a=\astar(1+\tau/2)$ gives
 \[
 \lambda_{\max}(\Hess F_{Q_a}(Y))=\tau,\qquad
 F_{Q_a}(Y)=c\SDP(Q_a)-n\tau/2 .
 \]
\end{enumerate}
\end{theorem}

\begin{proof}
Identify $\R^k$ with $\one^\perp$ in $\R^{k+1}$ and take the directed
edges of a regular simplex,
\begin{equation}\label{eq:edges}
 y_{ij}=(e_i-e_j)/\sqrt2,\qquad 1\le i\ne j\le k+1 .
\end{equation}
Odd moments vanish by antipodality, and $\sum_{i\ne j}y_{ij}y_{ij}^\top
=(k+1)I-ee^\top$. The $\dim\Sym_k$ outer products for $i<j$ are
independent, each with its own off-diagonal support. Opposite edges
give identical products, so $n$ is minimal among antipodal frames
satisfying~\eqref{eq:span}. Appendix~\ref{app:spectrum} verifies both
conditions for the fourth-moment construction as well.

For $a<\astar$, zero curvature in~\eqref{eq:decomp} requires $b=0$
and $W=YA$. Tangency gives $y_i^\top Ay_i=0$, so~\eqref{eq:span}
forces $A^\top=-A$. Thus only rotations have zero curvature.

Suppose $Z_j\to Y$ off the orbit with $F_{Q_a}(Z_j)\ge F_{Q_a}(Y)$.
Rotate each $Z_j$ to minimize its distance to $Y$. Then $Z_j-Y$
is orthogonal to the orbit tangent at $Y$. A subsequential limit of
the normalized differences is a unit tangent field orthogonal to
rotations. Its curvature is nonnegative because $Q_aY=Y$ gives
\[
 F_{Q_a}(Z)-F_{Q_a}(Y)=\ip{Z-Y}{(Q_a-I)(Z-Y)}
 \quad (Z\in\cM).
\]
This contradicts~\eqref{eq:decomp}.

For $a\ge\astar$, equation~\eqref{eq:decomp} gives largest eigenvalue
$2(ac-1)$, attained on $C(b)$ for $b\ne0$. At $\astar$,
Theorem~\ref{thm:strict} rules out a local maximum. By~\eqref{eq:moments}
and~\eqref{eq:span}, evaluations of quadratic forms span a subspace
of dimension $\dim\Sym_k$ orthogonal to $\Range Y$.
Thus $n\ge k+\dim\Sym_k>k+\astar$, so $(Q_{\astar})_{ii}<1$ and
a nonzero single-row variation has negative curvature. The values
follow from~\eqref{eq:values}.
\end{proof}

By Theorems~\ref{thm:strict} and~\ref{thm:sharp}, $c$ is the unattained
infimum of $F_Q(Y)/\SDP(Q)$ over local maxima for nonzero PSD costs,
even for strict maxima modulo rotations at cost rank $k+1$.
In these examples $I-P_e-P_Y$ is a projection with
constant positive diagonal $1-(k+1)/n$. Dividing by this diagonal
produces a correlation matrix annihilated by $Q_a$. Hence $\SDP(-Q_a)=0$,
so both the loss $1/k$ and the coefficient $1/2$ of $n\tau$ in
\eqref{eq:range} are sharp, the latter with the former fixed.
Condition~\eqref{eq:span} is also necessary for strictness within this
family. If $0\ne H\in\Sym_k$ satisfies $y_i^\top H y_i=0$ for every
$i$, then $Y(I+tH)^{1/2}$ is feasible for small $t$ and preserves the
value while changing the Gram matrix.

\subsection{Classification of second-order critical points at equality}
\begin{proposition}\label{prop:class}
Suppose $Q\succeq0$ has rank $k+1$ and $Y$ is second-order critical
with $F_Q(Y)=c\SDP(Q)$. After deleting zero rows and columns of $Q$ and
simultaneously changing signs of corresponding rows of $Y$ and rows
and columns of $Q$, the pair has the form~\eqref{eq:moments}--\eqref{eq:Qa}
with $a=\astar$ and $d_i=y_i^\top(QY)_i$. Conversely, every such
weighted pair gives equality. The SDP optimizer is unique and has
rank one on the retained indices.
\end{proposition}
\begin{proof}
As in Theorem~\ref{thm:rank}, $D\succ0$ on the retained indices and
$Y$ must have rank $k$ since $F_Q(Y)<\SDP(Q)$. By~\eqref{eq:equality},
$B$ in~\eqref{eq:B} acts as the identity on $\Range(D^{1/2}Y)$ and
as $\astar I$ on $\Range(D^{1/2}U)$ for every optimizer $UU^\top$.
Since $\astar>1$, the two eigenspaces are orthogonal. The eigenvalue
$1$ already has multiplicity at least $k$, while $\rank(B)=k+1$.
The $\astar$-eigenspace is nonzero because an SDP optimizer exists,
and hence it is exactly one-dimensional. For every optimizer $UU^\top$,
$\Range(U)$ is therefore the same fixed line, obtained from that
eigenspace by applying $D^{-1/2}$. The unit diagonal forces each
optimizer to be the same matrix $ss^\top$ with $s_i=\pm1$.
Conjugate $Q$ by $\Diag(s)$
and multiply $Y$ on the left by $\Diag(s)$ so that $s=\one$.
Orthogonality of the two eigenspaces gives $Y^\top d=0$.

Pairing~\eqref{eq:certificate} with $\one\one^\top$ gives
$0\ge\ip{Q}{G}/k\ge0$. Because $Q,G\succeq0$,
$\ip{Q}{G}=\norm{G^{1/2}Q^{1/2}}_F^2=0$ implies $GQ=0$. Since
$cQ\one=d$ and $QY=DY$, we have $Gd=0$ and $GDY=0$.
By the Gram definition of $G$, these identities say
\[
 \sum_i d_i(y_i y_i^\top-I/k)=0,\qquad
 \sum_i d_i y_{ij}(y_i y_i^\top-I/k)=0\quad(1\le j\le k).
\]
Together with $Y^\top d=0$ these are~\eqref{eq:moments}.
The spectral decomposition of $B$ now gives
$Q=(\astar dd^\top+kDYY^\top D)/T$.
Conversely, \eqref{eq:values} and~\eqref{eq:decomp} give the claim.
\end{proof}

\section{Width two and binary rounding}\label{sec:round}
For $k=2$, write $y_i=(\cos\theta_i,\sin\theta_i)^\top$ and set
$x_i(\phi)=\operatorname{sign}\cos(\theta_i-\phi)$. We scan the open
intervals between consecutive sign changes and retain the best cut.
Boundary cuts are understood as one-sided limits. Write $R_Q(Y)$
for the resulting value.

\begin{theorem}[Width-two framework guarantee]\label{thm:round}
For $Q\succeq0$ and any $\tau$-concave point of width two,
\begin{equation}\label{eq:circle}
 R_Q(Y)\ge\frac8{\pi^2} F_Q(Y)
 \ge\frac4{\pi^2}\SDP(Q)-\frac{4n\tau}{\pi^2}.
\end{equation}
For nonzero PSD costs, both $R_Q(Y)/\OPT(Q)$ and $R_Q(Y)/\SDP(Q)$
have infimum $4/\pi^2$ over local maxima.
\end{theorem}
\begin{proof}
For uniform $\phi\in[0,2\pi)$ put $u=(\cos\phi,\sin\phi)^\top$
and $x=x(\phi)$. By symmetry $\E[uu^\top]=I/2$ and
$\E[xu^\top]=(2/\pi)Y$, since $\E|\cos\phi|=2/\pi$. Hence
\[
 \E[xx^\top]-\frac{8}{\pi^2}YY^\top
 =\E\left[\left(x-\frac4\pi Yu\right)
          \left(x-\frac4\pi Yu\right)^\top\right]\succeq0 .
\]
Pair with $Q$ and use that the best cut dominates the mean.
Theorem~\ref{thm:bound} gives the second inequality.

For even $n\ge6$, let $y_j=(\cos\theta_j,\sin\theta_j)^\top$ with
$\theta_j=2\pi j/n$, $0\le j<n$. Opposite vertices cancel odd moments,
and the sums of $e^{2\mathrm i\theta_j}$ and $e^{4\mathrm i\theta_j}$
vanish, giving~\eqref{eq:moments} and~\eqref{eq:span}.
Use $Q_a$ from~\eqref{eq:Qa} with unit weights and $1<a<2$.
By Theorem~\ref{thm:sharp} this frame is a strict local maximum
modulo rotations. Each open interval selects $n/2$ consecutive
vertices, so $e^\top x=0$. Summing the
geometric progression gives
\[
 \left|\sum_{j=0}^{n-1}x_j e^{\mathrm i\theta_j}\right|
 =\frac{2}{\sin(\pi/n)},\qquad
 \frac{R_{Q_a}(Y)}{\OPT(Q_a)}=\frac{8}{a n^2\sin^2(\pi/n)}.
\]
This tends to $4/\pi^2$ as $n\to\infty$ and $a\uparrow2$.
\end{proof}
The guarantee concerns the best hyperplane cut of the supplied factor.
Other rules can do better on these instances. For example, $e$ itself
is optimal.

\paragraph{Extension to higher widths.}
For general $k$ let $R_Q(Y)$ denote the best value among
$x(u)=\operatorname{sign}(Yu)$ with $u\in\Sph^{k-1}$ and no zero
entries in $Yu$. For uniform $u$ on the sphere, put
\[
 \mu_k=\E|u_1|=\frac{\Gamma(k/2)}{\sqrt\pi\,\Gamma((k+1)/2)}.
\]
\begin{proposition}\label{prop:round}
At a $\tau$-concave point for $Q\succeq0$,
\begin{equation}\label{eq:round}
 R_Q(Y)\ge k\mu_k^2 F_Q(Y)
 \ge (k-1)\mu_k^2 \SDP(Q)-\frac{k\mu_k^2 n\tau}{2}.
\end{equation}
Over local maxima for nonzero PSD costs, the infimum of both
$R_Q(Y)/\OPT(Q)$ and $R_Q(Y)/\SDP(Q)$ is $(k-1)\mu_k^2$.
\end{proposition}
\begin{proof}
The formula for $\mu_k$ follows by integrating the density proportional
to $(1-s^2)^{(k-3)/2}$ on $[-1,1]$. Rotational symmetry gives
$\E[x(u)u^\top]=\mu_kY$ and $\E[uu^\top]=I/k$. Thus, with $x=x(u)$,
\[
 \E[xx^\top]-k\mu_k^2 YY^\top
   =\E[(x-k\mu_kYu)(x-k\mu_kYu)^\top]\succeq0.
\]
Pairing with $Q$ gives the rounding factor of~\cite[Lemma~1 and Theorem~2]{BOFV10}.
Now apply~\eqref{eq:main-bound}.

For sharpness, concatenate $N$ independently and uniformly rotated
copies of~\eqref{eq:edges}. Every resulting frame is antipodal and
satisfies~\eqref{eq:moments} and~\eqref{eq:span} with unit weights.
We may choose the rotations so that, as $N\to\infty$,
\begin{equation}\label{eq:uniform}
 \max_{\norm w=1}\frac1n\sum_i |w^\top y_i|\longrightarrow\mu_k .
\end{equation}
Indeed, for each fixed $w$ the averages over the copies are independent
with common mean $\mu_k$. Apply the strong law on a countable dense
subset and use the common Lipschitz constant one and compactness to
obtain uniform convergence.

Antipodality gives $\one^\top x=0$ for every admissible cut.
By~\eqref{eq:uniform} we have
\[
 \frac{\norm{Y^\top x}}n
 =\max_{\norm w=1}\frac1n\sum_i x_i w^\top y_i
 \le \mu_k+o(1)
 \quad\text{uniformly in } x .
\]
Consequently, $x^\top Q_a x=k\norm{Y^\top x}^2/n$ gives
\[
 \frac{R_{Q_a}(Y)}{\OPT(Q_a)}
 =\frac{R_{Q_a}(Y)}{\SDP(Q_a)}
 \le\frac{k}{a}(\mu_k+o(1))^2 .
\]
Take $1<a<\astar$ and then let $a\uparrow\astar$.
Theorem~\ref{thm:sharp} supplies strict local maxima throughout.
Taking $a=\astar(1+\tau/2)$ instead yields asymptotic equality
in~\eqref{eq:round} after division by $n$ for each fixed $\tau\ge0$.
\end{proof}

\section{Concluding remarks}
The value comparison is governed by the dual certificate
$$
 D+\frac{\tau}{2}I\succeq cQ+\frac1k(Q\circ G).
$$
Maximizing the right side over the elliptope gives the curvature
bound; pairing with an optimizer gives the equality identities; and
for $\rank Q\le k$ the rank count turns the certificate into
$\SDP(Q)\le F_Q(Y)$. At cost rank $k+1$, the single remaining
eigenvalue gives the additive bound $\OPT(Q)/k$, while vanishing of
the Schur term $Q\circ G$ produces the weighted moment frames and
their equality classification. At the critical parameter the frame is
a degenerate saddle, so $(k-1)/k$ is an unattained infimum over local
maximizers.

Two features delimit the scope. Positive semidefiniteness enters the
Schur-product step and the rank threshold; a diagonal shift removes
the former but can change the rank, so the threshold does not extend
to arbitrary symmetric costs. The sharpness frames are antipodal with
unit weights. Whether a finite frame attains the width-$k$ infimum
$(k-1)\mu_k^2$, and whether the rank-$(k+1)$ equality classification
extends to symmetric costs that are not positive semidefinite, remain
open.

\clearpage
\appendix
\section{Full spectra for two finite frames}\label{app:spectrum}
This appendix uses unit weights. Let $\Pi$ be the row-wise tangent
projection, and for a $k\times k$ matrix $A$ define
\[
 \Phi(A)=\Pi(YA),\qquad
 \mathcal T(A)=\frac{k}{n}\sum_i y_i y_i^\top(y_i^\top A y_i).
\]
By~\eqref{eq:moments}, $\one^\top\Phi(A)=0$ and
$(k/n)Y^\top\Phi(A)=A-\mathcal T(A)$. It follows that
\begin{equation}\label{eq:transfer}
 \Hess F_{Q_a}(Y)[\Phi(A)]=-2\Phi(\mathcal T(A)),\qquad
 \norm{\Phi(A)}_F^2=\frac nk\ip{A}{A-\mathcal T(A)} .
\end{equation}
Indeed, the Hessian acts as $2\Pi(Q_a-I)$ on tangent fields.
By~\eqref{eq:decomp}, the $k$-dimensional space of fields $C(b)$
has eigenvalue $2(ac-1)$ and is orthogonal to $\Range\Phi$.
Skew-symmetric $A$ give the $k(k-1)/2$ rotation directions,
with eigenvalue zero. A tangent field orthogonal to all $C(b)$ and
$\Phi(A)$ satisfies $\one^\top V=0$ and $Y^\top V=0$, hence has
eigenvalue $-2$. It remains to diagonalize $\mathcal T$ on $\Sym_k$.

\paragraph{Simplex edges.}
Set $m=k+1$. For each unordered edge $f$ let $H_f=y_f y_f^\top$ and
let $B$ be the unsigned vertex-edge incidence matrix of the complete
graph on $m$ vertices. Then
\[
 (\ip{H_f}{H_g})_{f,g}=\tfrac12 I+\tfrac14 B^\top B,\qquad
 BB^\top=(m-2)I+\one\one^\top .
\]
The first identity counts shared endpoints.
Since the $H_f$ form a basis and each edge appears twice,
$\mathcal T$ on $\Sym_k$ has the spectrum of $2/m$ times this
Gram matrix. Its eigenvalues are $1$, $1/2$ and $1/m$, with
multiplicities $1$, $m-1$ and $m(m-3)/2$. The last value is absent when $m=3$.

\paragraph{A frame with spherical fourth moments.}
Put total mass $2/(k+2)$ uniformly on the $2k$ signed coordinate
vectors and $k/(k+2)$ uniformly on $\{\pm1/\sqrt k\}^k$.
Equivalently take $2^k$ copies of each axis vector and $k^2$ copies of
each cube vertex, giving $n=k(k+2)2^k$.
Sign and permutation symmetry imply~\eqref{eq:moments}.
For distinct coordinates $p,q$ the fourth moments are
$\E y_p^4=3/[k(k+2)]$ and $\E y_p^2y_q^2=1/[k(k+2)]$.
Thus $\mathcal T(A)=(2A+\tr(A)I)/(k+2)$ on $\Sym_k$. In particular,
\[
 \E(y^\top A y)^2=\frac{2\norm A_F^2+(\tr A)^2}{k(k+2)}>0
 \qquad (0\ne A\in\Sym_k).
\]
This proves~\eqref{eq:span}, so Theorem~\ref{thm:sharp} applies to this
frame as well.

In both cases $\mathcal T(I)=I$ and only scalar multiples of $I$
vanish under $\Phi$, by~\eqref{eq:transfer}. The table gives the
complete spectrum. Multiplicities are added if eigenvalues coincide.
\begin{center}
\small
\begin{tabular}{@{}llc@{}}
\toprule
Frame & Hessian eigenvalue & Multiplicity\\
\midrule
Both & $2(ac-1)$ & $k$\\
Both & $0$ & $k(k-1)/2$\\
Both & $-2$ & $n(k-1)-k^2-k+1$\\
\midrule
Simplex edges & $-1$ & $k$\\
Simplex edges & $-2/(k+1)$ & $(k+1)(k-2)/2$\\
Spherical fourth moments & $-4/(k+2)$ & $k(k+1)/2-1$\\
\bottomrule
\end{tabular}
\end{center}


\clearpage
\begingroup
\small
\begin{thebibliography}{99}
\bibitem{GW95} M. X. Goemans and D. P. Williamson,
Improved approximation algorithms for maximum cut and satisfiability
problems using semidefinite programming,
\emph{J. ACM} 42 (1995), 1115--1145.
\bibitem{Nes98} Y. Nesterov,
Semidefinite relaxation and nonconvex quadratic optimization,
\emph{Optim. Methods Softw.} 9 (1998), 141--160.
\bibitem{NWY00} Y. Nesterov, H. Wolkowicz, and Y. Ye,
Semidefinite programming relaxations of nonconvex quadratic optimization,
in H. Wolkowicz, R. Saigal, and L. Vandenberghe (eds.),
\emph{Handbook of Semidefinite Programming}, Kluwer, 2000, 361--419.
\bibitem{BOFV10} J. Bri\"et, F. M. de Oliveira Filho, and F. Vallentin,
The positive semidefinite Grothendieck problem with rank constraint,
\emph{ICALP 2010, Part I}, LNCS 6198 (2010), 31--42.
\bibitem{BOFV14} J. Bri\"et, F. M. de Oliveira Filho, and F. Vallentin,
Grothendieck inequalities for semidefinite programs with rank constraint,
\emph{Theory Comput.} 10 (2014), 77--105.
\bibitem{BMZ02} S. Burer, R. D. C. Monteiro, and Y. Zhang,
Rank-two relaxation heuristics for MAX-CUT and other binary quadratic
programs, \emph{SIAM J. Optim.} 12 (2002), 503--521.
\bibitem{BM03} S. Burer and R. D. C. Monteiro,
A nonlinear programming algorithm for solving semidefinite programs via
low-rank factorization, \emph{Math. Program.} 95 (2003), 329--357.
\bibitem{BM05} S. Burer and R. D. C. Monteiro,
Local minima and convergence in low-rank semidefinite programming,
\emph{Math. Program.} 103 (2005), 427--444.
\bibitem{JBAS10} M. Journ\'ee, F. Bach, P.-A. Absil, and R. Sepulchre,
Low-rank optimization on the cone of positive semidefinite matrices,
\emph{SIAM J. Optim.} 20 (2010), 2327--2351.
\bibitem{BVB16} N. Boumal, V. Voroninski, and A. S. Bandeira,
The non-convex Burer--Monteiro approach works on smooth semidefinite
programs, \emph{Adv. Neural Inf. Process. Syst.} 29 (2016), 2757--2765.
\bibitem{BVB20} N. Boumal, V. Voroninski, and A. S. Bandeira,
Deterministic guarantees for Burer--Monteiro factorizations of smooth
semidefinite programs, \emph{Comm. Pure Appl. Math.} 73 (2020), 581--608.
\bibitem{WW20} I. Waldspurger and A. Waters,
Rank optimality for the Burer--Monteiro factorization,
\emph{SIAM J. Optim.} 30 (2020), 2577--2602.
\bibitem{OSV22} L. O'Carroll, V. Srinivas, and A. Vijayaraghavan,
The Burer--Monteiro SDP method can fail even above the Barvinok--Pataki
bound, \emph{Adv. Neural Inf. Process. Syst.} 35 (2022), 31254--31264.
\bibitem{BBV16} A. S. Bandeira, N. Boumal, and V. Voroninski,
On the low-rank approach for semidefinite programs arising in
synchronization and community detection,
\emph{Proc. COLT}, PMLR 49 (2016), 361--382.
\bibitem{Boumal16} N. Boumal,
Nonconvex phase synchronization,
\emph{SIAM J. Optim.} 26 (2016), 2355--2377.
\bibitem{REW25} F. Rakoto Endor and I. Waldspurger,
Benign landscape for Burer--Monteiro factorizations of MaxCut-type
semidefinite programs,
\href{https://arxiv.org/abs/2411.03103v2}{arXiv:2411.03103v2}, 2025.
\bibitem{McRae26} A. D. McRae,
Benign landscapes for synchronization on spheres via normalized
Laplacian matrices,
\href{https://arxiv.org/abs/2503.18801v2}{arXiv:2503.18801v2}, 2026.
\bibitem{Mon16} A. Montanari,
A Grothendieck-type inequality for local maxima,
\href{https://arxiv.org/abs/1603.04064}{arXiv:1603.04064}, 2016.
\bibitem{MMMO17} S. Mei, T. Misiakiewicz, A. Montanari, and R. I. Oliveira,
Solving SDPs for synchronization and MaxCut problems via the
Grothendieck inequality, \emph{Proc. COLT}, PMLR 65 (2017), 1476--1515.
\bibitem{BAC19} N. Boumal, P.-A. Absil, and C. Cartis,
Global rates of convergence for nonconvex optimization on manifolds,
\emph{IMA J. Numer. Anal.} 39 (2019), 1--33.
\bibitem{EOPV22} M. A. Erdogdu, A. Ozdaglar, P. A. Parrilo, and N. D. Vanli,
Convergence rate of block-coordinate maximization Burer--Monteiro
method for solving large SDPs, \emph{Math. Program.} 195 (2022), 243--281.
\end{thebibliography}
\endgroup
\end{document}